\documentclass{birkjour}

\usepackage{amsmath,amssymb}
\usepackage{enumitem}
\usepackage{tikz}
\usepackage[colorlinks=true,linkcolor=blue,citecolor=blue,urlcolor=blue]{hyperref}

\allowdisplaybreaks
\numberwithin{equation}{section}

\theoremstyle{plain}
\newtheorem{theorem}{Theorem}[section]
\newtheorem{lemma}[theorem]{Lemma}
\newtheorem{proposition}[theorem]{Proposition}
\newtheorem{corollary}[theorem]{Corollary}
\theoremstyle{definition}
\newtheorem{definition}[theorem]{Definition}

\begin{document}

\title[Finite-window hierarchy]{An infinite strictly increasing hierarchy of finite-window asymptotic contractions}

\author[Shi]{Jie Shi}

\address{%
Department of Mathematics and Statistics, Hubei Engineering University,\\
272 Traffic Avenue, Xiaogan, 432000, Hubei, China}

\email{shijie@whu.edu.cn}

\thanks{Corresponding author.}



\date{}

\begin{abstract}
Kirk's asymptotic contraction theorem estimates the iterates of a map through a modulus of the initial distance. A recent relaxation replaces the initial distance by two comparison quantities constructed directly from the map, one serving as a lower bound and the other as an upper bound. In this paper we study finite-window versions of these quantities. For each window length we introduce a class of maps and prove a fixed point theorem. If a map in the class has a bounded orbit and the underlying space is complete, then it has a unique fixed point, to which every orbit converges. The main result is that these finite-window classes form an infinite strictly increasing chain beginning with the classical one-step case. As the window length increases, the condition becomes strictly weaker. The strictness is demonstrated by explicit examples on complete metric trees. The union of all finite-window classes also satisfies the same fixed point theorem. We also show that the hierarchy can be extended to contain the full original Kirk class, with regularity required only on the finite-window branch.
\end{abstract}

\maketitle

\section{Introduction}

Fixed point theory has developed along both topological and metric lines. In the topological direction, Brouwer \cite{Brouwer1912} showed that every continuous map \(T:C\to C\) on a compact convex set \(C\subset\mathbb R^n\) satisfies \(Tx=x\) for some \(x\in C\), and Schauder \cite{Schauder1930} extended the statement to compact operators on closed bounded convex subsets of Banach spaces. In the metric direction, the contraction mapping principle of Banach \cite{Banach1922} gives a constructive existence and uniqueness result for self-maps satisfying a uniform Lipschitz condition. For a constant \(\alpha\in[0,1)\), the condition is
\begin{equation}
d(Tx,Ty)\le \alpha\,d(x,y)\qquad(x,y\in X),
\end{equation}
and the proof produces the fixed point as the limit of the Picard iterates. The theorem has become a basic tool in nonlinear analysis, differential equations, numerical methods, and optimization.

Much of the later metric fixed point theory concerns weakening the contractive hypothesis while preserving the existence, uniqueness, and convergence conclusion of Banach's theorem. Browder \cite{Browder1965} established fixed point theorems for nonexpansive maps on closed bounded convex subsets of uniformly convex Banach spaces, and Kirk \cite{Kirk1965} extended the result to reflexive spaces with normal structure. Nonexpansive maps are characterized by
\begin{equation}
d(Tx,Ty)\le d(x,y)\qquad(x,y\in X),
\end{equation}
and the geometric assumptions on the domain supply the weak compactness and normal structure needed for a fixed point. Edelstein \cite{Edelstein1962} considered the strict condition
\begin{equation}
d(Tx,Ty)<d(x,y)\qquad(x\ne y)
\end{equation}
on compact metric spaces. Rakotch \cite{Rakotch1962} used, on complete metric spaces, the nonlinear contractive bound
\begin{equation}
d(Tx,Ty)\le \alpha\bigl(d(x,y)\bigr)\,d(x,y),
\end{equation}
where \(\alpha\colon(0,\infty)\to[0,1)\) is nonincreasing. A decisive step was taken by Boyd and Wong \cite{BoydWong1969}, who considered continuous maps \(T\) of a metric space \((X,d)\) satisfying
\begin{equation}\label{eq:bw}
d(Tx,Ty)\le \psi\bigl(d(x,y)\bigr)
\qquad(x,y\in X)
\end{equation}
for a function \(\psi\colon[0,\infty)\to[0,\infty)\) that is upper semicontinuous, with \(\psi(0)=0\) and \(\psi(t)<t\) for \(t>0\). Such a function is called a Boyd--Wong function. If \(X\) is complete, such a map has a unique fixed point. Meir and Keeler \cite{MeirKeeler1969} introduced the local condition
\begin{equation}
\forall\varepsilon>0\ \exists\delta>0\quad\text{such that}\quad
\varepsilon\le d(x,y)<\varepsilon+\delta
\implies d(Tx,Ty)<\varepsilon.
\end{equation}
\'{C}iri\'{c} \cite{Ciric1974} introduced the quasi-contraction condition
\begin{equation}
d(Tx,Ty)\le q\max\{d(x,y),d(x,Tx),d(Ty,y),d(Tx,y),d(Ty,x)\},
\end{equation}
with \(0\le q<1\). These developments moved the theory from a single Lipschitz constant toward nonlinear moduli and multi-distance comparisons.

Kirk \cite{Kirk2003} carried this relaxation to the iterates. A continuous map \(T\colon X\to X\) is an \emph{asymptotic contraction} if there exist functions \(\psi_n\colon[0,\infty)\to[0,\infty)\) such that
\begin{equation}\label{eq:kirk}
d(T^nx,T^ny)\le \psi_n\bigl(d(x,y)\bigr)
\qquad(x,y\in X,\ n\ge0),
\end{equation}
and \((\psi_n)\) converges uniformly on \([0,\infty)\) to a Boyd--Wong function \(\psi\). Kirk proved that if some orbit of \(T\) is bounded, then \(T\) has a unique fixed point \(z\), and \(T^nx\to z\) for every \(x\in X\). This result opened a separate line of research. Suzuki \cite{Suzuki2005} developed asymptotic contractions of Meir--Keeler type. Kirk and Xu \cite{KirkXu2008} introduced asymptotic pointwise contractions, defined by
\begin{equation}
d(T^nx,T^ny)\le \alpha_n(x)\,d(x,y)\quad(n\ge1),\qquad
\alpha_n(x)\to\alpha(x)\in[0,1),
\end{equation}
where the coefficient depends on the base point \(x\). Lindstr\"om and Ross \cite{LindstromRoss2023} gave a nonstandard proof. In these works the comparison is made at the initial distance, possibly with state-dependent coefficients, and the estimate compares the two orbits at equal times.

In \cite{Shi2026} a relaxed class was introduced in which the initial distance is replaced by two quantities constructed directly from the map. For a self-map \(T\) put
\begin{equation}
P_T(x,y):=\min\{d(x,y),d(x,Ty),d(Tx,y),d(Tx,Ty)\},
\end{equation}
\begin{equation}\label{eq:LU1}
\begin{gathered}
L_T(x,y):=
\begin{cases}
P_T(x,y),&P_T(x,y)>0,\\
d(Tx,Ty),&P_T(x,y)=0,
\end{cases}\\[1mm]
U_T(x,y):=\max\{d(x,y),d(Tx,x),d(Ty,y),d(Tx,Ty)\}.
\end{gathered}
\end{equation}
The quantities satisfy
\begin{equation}
L_T(x,y)\le d(Tx,Ty)\le U_T(x,y),\qquad d(x,y)\le U_T(x,y).
\end{equation}
The class of \emph{relaxed asymptotic contractions} consists of those continuous maps for which there exist moduli satisfying
\begin{equation}\label{eq:relaxed1}
L_T(T^nx,T^ny)\le \psi_n\bigl(U_T(x,y)\bigr)
\qquad(x,y\in X,\ n\ge0),
\end{equation}
with local uniform convergence to a Boyd--Wong function. The main theorem of \cite{Shi2026} shows that the fixed point conclusion of Kirk's theorem remains valid for this class. The question whether this class is strictly larger than Kirk's class was left open in \cite{Shi2026}.

In this paper we study a finite-window version of this construction. For \(K\ge1\), the one-step quantities are replaced by their \(K\)-window analogues. The lower quantity is built from the cross distances between \(x,Tx,\dots,T^Kx\) and \(y,Ty,\dots,T^Ky\), while the upper quantity combines the aligned distances of the two windows with the one-step increments. The resulting condition is
\begin{equation}
L_T^{(K)}(T^nx,T^ny)\le \psi_n\bigl(U_T^{(K)}(x,y)\bigr),
\end{equation}
which defines a class \(\mathcal C_K\). For \(K=1\) this is the class of \cite{Shi2026} with moduli required to be locally bounded, and \(\mathcal C_0\) denotes Kirk's class under the same convention. We refer to \(\mathcal C_1\) and \(\mathcal C_0\) as the regular Shi and regular Kirk classes. As \(K\) increases, the lower quantity decreases and the upper quantity increases, so these classes are nested. The central question is whether the inclusions are strict at every level.

We show that these inclusions are strict at every level. For this purpose we construct complete metric trees in which a single large scale is placed beyond the reach of the \(K\)-window. All distances visible inside the \(K\)-window remain small, while a larger scale becomes visible after \(K+1\) iterations. The resulting map shifts vertices towards the root and has a unique fixed point, to which every orbit converges. This construction produces a map
\begin{equation}
T_K\in\mathcal C_{K+1}\setminus\mathcal C_K,
\end{equation}
and hence the strict chain
\begin{equation}
\mathcal C_0\subsetneq\mathcal C_1\subsetneq\mathcal C_2\subsetneq\cdots.
\end{equation}
The same construction also yields the strict inclusion at the base level \(\mathcal C_0\subsetneq\mathcal C_1\). Moreover, the fixed point theorem remains valid for every finite-window class. If \(T\in\mathcal C_K\) has a bounded orbit, then \(T\) has a unique fixed point, and every orbit converges to it. The definitions also exhibit a triangular structure. At a fixed time \(n\), only window lengths \(K\le n\) can obstruct membership, and the union of all finite-window classes inherits the fixed point theorem. The regular hierarchy also admits a formal saturation by the original Kirk class. The resulting chain contains the full original Kirk class, while regularity is required only on the window branch. The finite-window classes themselves are unchanged.

\section{Finite-window classes and the fixed point theorem}\label{sec:prelim}

Throughout, \((X,d)\) is a metric space and \(T\colon X\to X\) is a self-map. All distances are taken with respect to \(d\).

A subset \(B\subset X\) is bounded if \(\sup_{u,v\in B}d(u,v)<\infty\). An orbit is bounded if its set of iterates is bounded.

For \(K\ge1\) and \(x,y\in X\) put
\begin{equation}\label{eq:PK}
P_T^{(K)}(x,y):=\min_{0\le i,j\le K}d(T^ix,T^jy).
\end{equation}
We define the lower and upper finite-window quantities recursively by
\begin{equation}\label{eq:LK}
L_T^{(1)}(x,y):=L_T(x,y),\quad
L_T^{(K)}(x,y):=
\begin{cases}
P_T^{(K)}(x,y),&P_T^{(K)}>0,\\[1mm]
L_T^{(K-1)}(x,y),&P_T^{(K)}=0,
\end{cases}\quad K\ge2,
\end{equation}
and
\begin{equation}\label{eq:UK}
\begin{aligned}
U_T^{(K)}(x,y):=
\max\Bigl\{&
\max_{0\le j\le K}d(T^jx,T^jy),\\
&\max_{0\le j<K}d(T^jx,T^{j+1}x),\
\max_{0\le j<K}d(T^jy,T^{j+1}y)
\Bigr\}.
\end{aligned}
\end{equation}
For \(K=1\), the quantities in \eqref{eq:LK} and \eqref{eq:UK} are exactly the one-step quantities \(L_T,U_T\) of \eqref{eq:LU1}. The quantity \(P_T^{(K)}\) is the minimum of all cross distances between the two \(K\)-windows. The quantity \(L_T^{(K)}\) descends through the levels until a positive value is found, and \(U_T^{(K)}\) combines the aligned distances of the two windows with the one-step increments inside each window.

\begin{definition}\label{def:CK}
For \(K\ge1\), let \(\mathcal C_K\) denote the class of continuous self-maps of metric spaces for which there exist functions \(\psi_n\colon[0,\infty)\to[0,\infty)\), bounded on every bounded interval, satisfying
\begin{equation}\label{eq:CK}
L_T^{(K)}(T^nx,T^ny)\le \psi_n\bigl(U_T^{(K)}(x,y)\bigr)
\qquad(x,y\in X,\ n\ge0),
\end{equation}
and such that \((\psi_n)\) converges uniformly on every bounded interval of \([0,\infty)\) to a Boyd--Wong function. The class \(\mathcal C_0\) denotes Kirk's class under the same convention. A continuous self-map belongs to \(\mathcal C_0\) if there are functions \(\psi_n\colon[0,\infty)\allowbreak\to[0,\infty)\), bounded on every bounded interval, converging uniformly on \([0,\infty)\) to a Boyd--Wong function and satisfying \eqref{eq:kirk}.
\end{definition}

Here the window length \(K\) is fixed, while \(n\) is the iteration index.

\begin{lemma}\label{lem:basicK}
For all \(x,y\in X\) and every \(K\ge1\), the following assertions hold.
\begin{enumerate}[label=(\roman*)]
\item \(P_T^{(K)},L_T^{(K)},U_T^{(K)}\) are nonnegative and symmetric.
\item \(L_T^{(K)}(x,y)\le d(Tx,Ty)\le U_T^{(K)}(x,y)\) and \(d(x,y)\le U_T^{(K)}(x,y)\).
\item for \(K\ge2\), \(L_T^{(K)}(x,y)\le L_T^{(K-1)}(x,y)\) and \(U_T^{(K)}(x,y)\ge U_T^{(K-1)}(x,y)\).
\item if \(x_n=T^nx\) and \(d_n=d(x_n,x_{n+1})\), then
\begin{equation}\label{eq:adjK}
L_T^{(K)}(x_n,x_{n+1})=d_{n+1},\qquad
U_T^{(K)}(x_n,x_{n+1})=\max_{0\le r\le K}d_{n+r}.
\end{equation}
\end{enumerate}
\end{lemma}

\begin{proof}
(i) Each distance in the definitions is nonnegative, and interchanging \(x\) and \(y\) only permutes the terms, so all three quantities are symmetric.

(ii) The inequality \(P_T^{(K)}\le d(Tx,Ty)\) follows by taking \(i=j=1\) in the minimum. We prove \(L_T^{(K)}\le d(Tx,Ty)\) by induction on \(K\). For \(K=1\) this is the corresponding property of \eqref{eq:LU1}. Suppose it holds for \(K-1\). If \(P_T^{(K)}(x,y)>0\), then
\begin{equation}
L_T^{(K)}(x,y)=P_T^{(K)}(x,y)\le d(Tx,Ty).
\end{equation}
If \(P_T^{(K)}(x,y)=0\), then
\begin{equation}
L_T^{(K)}(x,y)=L_T^{(K-1)}(x,y)\le d(Tx,Ty).
\end{equation}
The remaining inequalities \(d(Tx,Ty)\le U_T^{(K)}(x,y)\) and \(d(x,y)\le U_T^{(K)}(x,y)\) are immediate from \eqref{eq:UK}, since \(d(x,y)\) corresponds to the aligned term \(j=0\).

(iii) Let \(K\ge2\). If \(P_T^{(K)}(x,y)>0\), then \(P_T^{(K)}(x,y)\le P_T^{(K-1)}(x,y)\) because the minimum is taken over a larger set. Moreover \(P_T^{(K-1)}(x,y)>0\), hence
\begin{equation}
L_T^{(K)}(x,y)=P_T^{(K)}(x,y)
\le P_T^{(K-1)}(x,y)=L_T^{(K-1)}(x,y).
\end{equation}
If \(P_T^{(K)}(x,y)=0\), then
\begin{equation}
L_T^{(K)}(x,y)=L_T^{(K-1)}(x,y).
\end{equation}
In either case \(L_T^{(K)}\le L_T^{(K-1)}\). The inequality for \(U_T^{(K)}\) follows directly from \eqref{eq:UK}, since all terms defining \(U_T^{(K-1)}\) are also present in \(U_T^{(K)}\).

(iv) Since \(x_{n+1}=Tx_n\), we have \(T^1x_n=x_{n+1}=T^0x_{n+1}\). Hence \(P_T^{(K)}(x_n,x_{n+1})=0\) for every \(K\ge1\). Iterating the fallback in \eqref{eq:LK} yields
\begin{equation}
L_T^{(K)}(x_n,x_{n+1})=L_T(x_n,x_{n+1})=d(Tx_n,Tx_{n+1})=d_{n+1}.
\end{equation}
For \(U_T^{(K)}\), the aligned distances are \(d_{n+j}\) for \(0\le j\le K\), while the increments in \eqref{eq:UK} lie among \(d_n,\dots,d_{n+K}\). This gives the second equality in \eqref{eq:adjK}.
\end{proof}

\begin{proposition}[Triangular redundancy]\label{prop:triangular}
For \(K\ge1\), \(0\le n<K\), and \(x,y\in X\),
\begin{equation}
L_T^{(K)}(T^nx,T^ny)\le U_T^{(K)}(x,y).
\end{equation}
Consequently, the inequalities in Definition~\ref{def:CK} for \(n=0,\dots,K-1\) are redundant. Replacing the finitely many initial moduli by \(\psi_n(t)=t\) makes them hold without changing the limit. Thus \(T\in\mathcal C_K\) if and only if the inequalities hold for all \(n\ge K\) with moduli that are bounded on bounded intervals and converge locally uniformly to a Boyd--Wong function. In particular, at a fixed time \(n\), the time-\(n\) inequality can obstruct membership only for \(K\le n\).
\end{proposition}

\begin{proof}
By Lemma~\ref{lem:basicK}(ii), applied to the pair \((T^nx,T^ny)\),
\begin{equation}
L_T^{(K)}(T^nx,T^ny)\le d(T^{n+1}x,T^{n+1}y).
\end{equation}
Since \(n+1\le K\), the right-hand side is one of the aligned terms in \(U_T^{(K)}(x,y)\). This proves the inequality.

For the redundancy, suppose that moduli \(\psi_n\) for \(n\ge K\) are bounded on bounded intervals, satisfy the required inequalities, and converge locally uniformly to a Boyd--Wong function. Define \(\psi_n(t)=t\) for \(n<K\). These finitely many functions are bounded on bounded intervals, and the limit of the sequence is unchanged. The inequality for \(n<K\) follows from the inequality just proved. Conversely, membership in \(\mathcal C_K\) trivially implies the condition for all \(n\ge K\).
\end{proof}

To simplify the estimates below, we replace the moduli by their monotone majorants.

\begin{lemma}\label{lem:majorant}
Let \(\psi_n\colon[0,\infty)\to[0,\infty)\), each bounded on every bounded interval, converge locally uniformly to a Boyd--Wong function \(\psi\). Define
\begin{equation}
h_n(t):=\sup_{0\le s\le t}\psi_n(s),\qquad
h(t):=\sup_{0\le s\le t}\psi(s).
\end{equation}
Then each \(h_n\) is finite, nondecreasing, and \(h_n\ge\psi_n\). Moreover, \(h_n\to h\) locally uniformly, and \(h\) is a nondecreasing Boyd--Wong function.
\end{lemma}

\begin{proof}
The monotonicity and the inequality \(h_n\ge\psi_n\) are immediate. Let \(M>0\). For \(0\le t\le M\),
\begin{equation}
|h_n(t)-h(t)|
\le \sup_{0\le s\le M}|\psi_n(s)-\psi(s)|\longrightarrow0
\end{equation}
as \(n\to\infty\). Hence \(h_n\to h\) uniformly on \([0,M]\). We have \(h(0)=0\). Since \(\psi\) is upper semicontinuous, \(h(t)\) is attained as a maximum of \(\psi\) on the compact interval \([0,t]\). For \(t>0\) every possible value \(\psi(s)\) with \(s\le t\) is strictly less than \(t\). This is clear for \(s=0\), for \(0<s<t\) one has \(\psi(s)<s<t\), and for \(s=t\) one has \(\psi(t)<t\). Hence \(h(t)<t\).

It remains to check right-continuity. Suppose \(t_k\downarrow t\) and \(\lim_kh(t_k)=L>h(t)\). Choose \(\delta>0\) with \(h(t)+\delta<L\). For all sufficiently large \(k\), we have \(h(t_k)>h(t)+\delta\), and hence there exists \(s_k\le t_k\) with \(\psi(s_k)>h(t)+\delta\). Passing to a subsequence, assume \(s_k\to s\). Since \(s_k\le t_k\) and \(t_k\downarrow t\), we have \(s\le t\). Upper semicontinuity of \(\psi\) at \(s\) yields
\begin{equation}
\psi(s)\ge\limsup_{k\to\infty}\psi(s_k)\ge h(t)+\delta,
\end{equation}
which is impossible because \(s\le t\) and therefore \(h(t)\ge\psi(s)\). Thus \(h\) is right-continuous, and consequently \(h\) is a nondecreasing Boyd--Wong function.
\end{proof}

Since \(h_n\ge\psi_n\), replacing \(\psi_n\) by \(h_n\) preserves the inequality \eqref{eq:CK}. When \(\psi_n\to\psi\) uniformly on \([0,\infty)\), the estimate above with the supremum over \([0,\infty)\) gives \(|h_n(t)-h(t)|\le\sup_{s\ge0}|\psi_n(s)-\psi(s)|\), so \(h_n\to h\) uniformly on \([0,\infty)\). Thus the normalization also applies to \(\mathcal C_0\), and we may assume throughout that all moduli under consideration are nondecreasing.

\begin{proposition}\label{prop:nested}
For every \(K\ge1\), \(\mathcal C_K\subseteq\mathcal C_{K+1}\). Moreover, \(\mathcal C_0\subseteq\mathcal C_1\).
\end{proposition}

\begin{proof}
Let \(T\in\mathcal C_K\) with nondecreasing moduli \(\psi_n\). By Lemma~\ref{lem:basicK}(iii),
\begin{equation}
L_T^{(K+1)}\le L_T^{(K)},\qquad U_T^{(K+1)}\ge U_T^{(K)}.
\end{equation}
Hence for all \(x,y,n\),
\begin{equation}
\begin{aligned}
L_T^{(K+1)}(T^nx,T^ny)
&\le L_T^{(K)}(T^nx,T^ny)\\
&\le \psi_n\bigl(U_T^{(K)}(x,y)\bigr)
\le \psi_n\bigl(U_T^{(K+1)}(x,y)\bigr).
\end{aligned}
\end{equation}
Thus \(T\in\mathcal C_{K+1}\).

Now let \(T\in\mathcal C_0\) with nondecreasing moduli \(\psi_n\) converging uniformly to a Boyd--Wong function \(\psi\). By Lemma~\ref{lem:basicK}(ii), for all \(x,y,n\),
\begin{equation}
L_T(T^nx,T^ny)
\le d(T^{n+1}x,T^{n+1}y)
\le \psi_{n+1}\bigl(d(x,y)\bigr)
\le \psi_{n+1}\bigl(U_T(x,y)\bigr).
\end{equation}
Therefore \(T\in\mathcal C_1\) with moduli \(\psi_{n+1}\).
\end{proof}

We begin with an estimate that will replace the safe estimate of \cite{Shi2026}.

\begin{lemma}[Finite-window safe estimate]\label{lem:safeK}
Let \(K\ge1\) and put
\begin{equation}
S_K(z):=\sum_{q=0}^{K-1}d(T^qz,T^{q+1}z).
\end{equation}
If \(L_T^{(K)}(u,v)>0\), then
\begin{equation}\label{eq:safeK}
d(Tu,Tv)\le L_T^{(K)}(u,v)+S_K(u)+S_K(v).
\end{equation}
\end{lemma}

\begin{proof}
If \(L_T^{(K)}(u,v)=d(Tu,Tv)\), the assertion is immediate. Otherwise, by the recursive definition \eqref{eq:LK}, there is \(j\in\{1,\dots,K\}\) such that
\begin{equation}
L_T^{(K)}(u,v)=P_T^{(j)}(u,v)>0.
\end{equation}
Let \(P_T^{(j)}(u,v)=d(T^iu,T^\ell v)\) with \(0\le i,\ell\le j\). By the triangle inequality,
\begin{equation}\label{eq:bridge}
d(Tu,Tv)\le
d(T^iu,T^\ell v)
+d(Tu,T^iu)
+d(T^\ell v,Tv).
\end{equation}
Now
\begin{equation}
d(Tu,T^iu)\le
\begin{cases}
d(Tu,u),&i=0,\\[1mm]
\displaystyle\sum_{q=1}^{i-1}d(T^qu,T^{q+1}u),&i\ge1,
\end{cases}
\end{equation}
and similarly for \(d(T^\ell v,Tv)\). In both cases the right hand side is bounded by \(S_K(u)\). The same holds on the \(v\)-side. Substituting into \eqref{eq:bridge} gives \eqref{eq:safeK}.
\end{proof}

With this estimate in place, we can now prove the finite-window version of the main theorem of \cite{Shi2026}.

\begin{theorem}\label{thm:fixed}
Let \((X,d)\) be a complete metric space, let \(K\ge1\), and let \(T\in\mathcal C_K\). Suppose that \(T\) has a bounded orbit. Then \(T\) has a unique fixed point \(z\), and \(T^nx\to z\) for every \(x\in X\).
\end{theorem}

\begin{proof}[Proof of Theorem~\ref{thm:fixed}]
By Lemma~\ref{lem:majorant} we may assume that the moduli \(\psi_n\) and their limit \(\psi\) are nondecreasing. Let \(x_n=T^nx_0\) be a bounded orbit and put \(d_n:=d(x_n,x_{n+1})\).

\smallskip
\noindent\textbf{Step 1. The increments vanish.}
For the adjacent pair \(x_n,x_{n+1}\), Lemma~\ref{lem:basicK}(iv) gives
\begin{equation}
L_T^{(K)}(x_n,x_{n+1})=d_{n+1},\qquad
U_T^{(K)}(x_n,x_{n+1})=\max_{0\le r\le K}d_{n+r}.
\end{equation}
Denote \(M_n:=\max_{0\le r\le K}d_{n+r}\). Applying \eqref{eq:CK} to the pair \((x_n,x_{n+1})\) with shift \(m\), we obtain
\begin{equation}
d_{n+m+1}\le\psi_m(M_n).
\end{equation}
For \(n\ge1\), taking \(m=n\) and \(m=n-1\), respectively, yields
\begin{equation}\label{eq:doubling}
d_{2n+1}\le\psi_n(M_n),\qquad d_{2n}\le\psi_{n-1}(M_n).
\end{equation}
Let \(r:=\limsup_{n\to\infty}d_n\). For each fixed \(s\), the sequence \((d_{n+s})\) has limsup \(r\), so \(M_n\) is the maximum of finitely many sequences with limsup \(r\). Hence \(\limsup_nM_n=r\). The orbit is bounded, so all \(M_n\) lie in a fixed bounded interval. Let \(\varepsilon>0\). By the local uniform convergence of \(\psi_m\) to \(\psi\), for all sufficiently large \(m\) and all \(t\) in this interval,
\begin{equation}
\psi_m(t)\le\psi(t)+\varepsilon.
\end{equation}
Since \(\psi\) is nondecreasing and \(M_n\le r+\varepsilon\) for all sufficiently large \(n\), it follows from \eqref{eq:doubling} that
\begin{equation}
d_{2n}\le\psi(r+\varepsilon)+\varepsilon,\qquad
d_{2n+1}\le\psi(r+\varepsilon)+\varepsilon
\end{equation}
for all sufficiently large \(n\). Taking the limit superior as \(n\to\infty\) and using
\begin{equation}
\max\Bigl\{\limsup_{n\to\infty}d_{2n},\limsup_{n\to\infty}d_{2n+1}\Bigr\}=r,
\end{equation}
we obtain \(r\le\psi(r+\varepsilon)+\varepsilon\). Letting \(\varepsilon\to0^+\) and using the right continuity of \(\psi\) yields \(r\le\psi(r)\), and the Boyd--Wong condition gives \(r=0\). Thus \(d_n\to0\).

\smallskip
\noindent\textbf{Step 2. The orbit is Cauchy.}
For \(n\ge0\) define
\begin{equation}
a_n:=\sup_{p\ge1}d(x_n,x_{n+p}).
\end{equation}
Let \(\varepsilon>0\). By Step~1 there exists \(N\) such that \(d_j\le\varepsilon\) for all \(j\ge N\). Let \(D\) be the diameter of the orbit. Then \(a_n\le D\) for all \(n\). Choose \(m\) so large that \(\psi_m(t)\le\psi(t)+\varepsilon\) for all \(t\in[0,D+2K\varepsilon]\). Now fix \(n\ge N\) and \(p\ge1\). Put
\begin{equation}
u:=T^mx_n=x_{n+m},\qquad v:=T^mx_{n+p}=x_{n+m+p}.
\end{equation}
Apply \eqref{eq:CK} to the pair \((x_n,x_{n+p})\) with shift \(m\) to obtain
\begin{equation}\label{eq:cauchy1}
L_T^{(K)}(u,v)\le \psi_m\bigl(U_T^{(K)}(x_n,x_{n+p})\bigr).
\end{equation}
We estimate the upper quantity. For \(0\le j\le K\), the triangle inequality and \(d_q\le\varepsilon\) for \(q\ge n\) give
\begin{equation}
d(T^jx_n,T^jx_{n+p})
=d(x_{n+j},x_{n+p+j})
\le a_n+2j\varepsilon
\le a_n+2K\varepsilon.
\end{equation}
The increments in \(U_T^{(K)}(x_n,x_{n+p})\) are at most \(\varepsilon\). Therefore
\begin{equation}\label{eq:UKbound}
U_T^{(K)}(x_n,x_{n+p})\le a_n+2K\varepsilon.
\end{equation}
Since \(u\) and \(v\) lie in the tail of the orbit after time \(n\), every increment of their first \(K\) steps is at most \(\varepsilon\). Hence
\begin{equation}
S_K(u)\le K\varepsilon,\qquad S_K(v)\le K\varepsilon.
\end{equation}
We claim that
\begin{equation}
d(Tu,Tv)\le L_T^{(K)}(u,v)+2K\varepsilon.
\end{equation}
If \(L_T^{(K)}(u,v)=0\), then iterating the fallback in \eqref{eq:LK} gives \(L_T(u,v)=0\), and hence \(d(Tu,Tv)=0\). Otherwise Lemma~\ref{lem:safeK} applies. In both cases the claim holds.
Combining this with \eqref{eq:cauchy1}, \eqref{eq:UKbound}, and the choice of \(m\), we arrive at
\begin{equation}\label{eq:cauchy2}
d(T^{n+m+1}x,T^{n+p+m+1}x)
\le \psi\bigl(a_n+2K\varepsilon\bigr)+(2K+1)\varepsilon.
\end{equation}
Since the right hand side is independent of \(p\ge1\), taking the supremum over \(p\) gives
\begin{equation}
a_{n+m+1}\le \psi\bigl(a_n+2K\varepsilon\bigr)+(2K+1)\varepsilon.
\end{equation}
Let \(A:=\limsup_{n\to\infty}a_n\), which is finite because the orbit is bounded. For any \(\delta>0\), we have \(a_n\le A+\delta\) for all sufficiently large \(n\). Since \(\psi\) is nondecreasing, the right hand side of the preceding inequality is eventually at most \(\psi(A+\delta+2K\varepsilon)+(2K+1)\varepsilon\). Taking the limit superior as \(n\to\infty\), and then letting \(\delta\to0^+\) and using the right continuity of \(\psi\), we obtain
\begin{equation}
A\le\psi\bigl(A+2K\varepsilon\bigr)+(2K+1)\varepsilon.
\end{equation}
Letting \(\varepsilon\to0^+\) and using the right continuity of the monotone Boyd--Wong function \(\psi\), we obtain \(A\le\psi(A)\), hence \(A=0\). Thus \((x_n)\) is Cauchy. Since \(X\) is complete, there exists \(z\in X\) with \(x_n\to z\). Continuity of \(T\) gives \(Tz=z\).

\smallskip
\noindent\textbf{Step 3. Uniqueness.}
Suppose \(p,q\) are fixed points with \(p\ne q\). Then
\begin{equation}
P_T^{(K)}(p,q)=d(p,q)>0,\qquad
U_T^{(K)}(p,q)=d(p,q),
\end{equation}
hence \(L_T^{(K)}(p,q)=d(p,q)\). Applying \eqref{eq:CK} to the pair \((p,q)\) with shift \(n\) gives
\begin{equation}
d(p,q)\le\psi_n\bigl(d(p,q)\bigr)
\qquad(n\ge0).
\end{equation}
Letting \(n\to\infty\) yields \(d(p,q)\le\psi(d(p,q))<d(p,q)\) unless \(d(p,q)=0\). Thus \(p=q\).

\smallskip
\noindent\textbf{Step 4. Convergence from arbitrary starting points.}
Let \(z\) be the fixed point found above and let \(y\in X\) be arbitrary. Put
\begin{equation}
y_n:=T^ny,\qquad b_n:=d(y_n,z),\qquad e_n:=d(y_n,y_{n+1}).
\end{equation}
Applying \eqref{eq:CK} to the pair \((y,z)\) gives
\begin{equation}
L_T^{(K)}(y_n,z)\le \psi_n\bigl(U_T^{(K)}(y,z)\bigr)\le C
\qquad(n\ge0),
\end{equation}
where \(C<\infty\) is an upper bound for the bounded sequence \(\bigl(\psi_n(U_T^{(K)}(y,z))\bigr)\). Since \(z\) is fixed,
\begin{equation}
P_T^{(K)}(y_n,z)=\min_{0\le i\le K}d(T^iy_n,T^iz)=\min_{0\le i\le K}b_{n+i}.
\end{equation}
If this minimum is positive, then it equals \(L_T^{(K)}(y_n,z)\) and is at most \(C\). If it is zero, it is trivially at most \(C\). Thus
\begin{equation}\label{eq:block}
\min_{0\le i\le K}b_{n+i}\le C
\qquad(n\ge0).
\end{equation}
Next, apply \eqref{eq:CK} to the pair \((y,Ty)\) at shift \(m\). By Lemma~\ref{lem:basicK}(iv),
\begin{equation}
L_T^{(K)}(y_m,y_{m+1})=e_{m+1}\le \psi_m\bigl(U_T^{(K)}(y,Ty)\bigr)\le C_1,
\end{equation}
where \(C_1\) is an upper bound for \(\bigl(\psi_m(U_T^{(K)}(y,Ty))\bigr)\). Hence \(e_1,e_2,\dots\) are bounded by \(C_1\), and \(e_0\) is a single finite number. For \(n\ge1\),
\begin{equation}
|b_{n+1}-b_n|\le d(y_{n+1},y_n)=e_n\le C_1,
\end{equation}
while \(|b_1-b_0|\le e_0\). By \eqref{eq:block}, every block of \(K+1\) consecutive terms of \((b_n)\) contains a term at most \(C\). Using these difference bounds, we obtain
\begin{equation}
b_n\le C+K C_1\quad(n\ge1),\qquad
b_0\le C+e_0+K C_1.
\end{equation}
Hence the orbit of \(y\) is bounded. Applying Steps~1 and~2 to this orbit shows that it converges to a fixed point of \(T\). By uniqueness this fixed point is \(z\). This completes the proof.
\end{proof}

For \(K=1\), this theorem is the version of the main theorem of \cite{Shi2026} for locally bounded moduli.

If \(X\) is bounded, every orbit is bounded, so the bounded-orbit hypothesis in Theorem~\ref{thm:fixed} is automatic.

\section{The strict hierarchy}\label{sec:hierarchy}

In this section we construct, for every \(K\ge0\), a map \(T_K\in\mathcal C_{K+1}\setminus\mathcal C_K\). Here \(\mathcal C_0\) is the locally bounded form of Kirk's class, while for \(K\ge1\) the class \(\mathcal C_K\) is defined by \eqref{eq:CK}. The construction uses a tree in which a hidden scale is placed at the outer end.

For \(K\ge1\), we place \(K+1\) unit edges at the outer end of a branch and an edge of length \(R\) immediately behind them. A \(K\)-window starting at the outer end sees only unit edges. After \(K\) iterations the edge of length \(R\) enters the adjacent pair, and the lower quantity takes the value \(R\). Since \(X_K\) contains every \(R\), no finite value at the unit scale can work. A \((K+1)\)-window reaches the edge of length \(R\) and absorbs the scale.

Fix \(K\ge0\). For every integer \(R\ge1\), let \(\Gamma_R\) be a finite path with vertices
\begin{equation}
v_{0,R}=0,\ v_{1,R},\dots,v_{R+K+1,R},
\end{equation}
where \(v_{0,R}\) is identified with a common root \(0\). The edge lengths are
\begin{equation}\label{eq:edges}
e_{j,R}:=
\begin{cases}
j,&1\le j\le R,\\
1,&R<j\le R+K+1.
\end{cases}
\end{equation}
Thus, moving outward from the root, the lengths are
\begin{equation}
1,2,\dots,R,\underbrace{1,\dots,1}_{K+1\text{ times}}.
\end{equation}
Let \(X_K\) be the union of all \(\Gamma_R\) equipped with the tree metric. For vertices in the same branch,
\begin{equation}
d(v_{i,R},v_{j,R})=\sum_{q=\min(i,j)+1}^{\max(i,j)}e_{q,R},
\end{equation}
and for vertices in different branches,
\begin{equation}
d(v_{i,R},v_{j,S})
=\sum_{q=1}^{i}e_{q,R}+\sum_{q=1}^{j}e_{q,S}.
\end{equation}
Define \(T_K\colon X_K\to X_K\) by
\begin{equation}\label{eq:TK}
T_K(v_{j,R})=v_{j-1,R}\quad(j\ge1),\qquad T_K(0)=0.
\end{equation}
Thus \(T_K\) moves every vertex one step towards the root and fixes the root.

\begin{figure}[htbp]
\centering
\begin{tikzpicture}[>=stealth,scale=1.05]
\node[circle,draw] (v0) at (0,0) {\(0\)};
\node[circle,draw] (v1) at (1.2,0) {};
\node (dots1) at (2.3,0) {\(\cdots\)};
\node[circle,draw] (vR) at (3.5,0) {};
\node[circle,draw] (vR1) at (4.7,0) {};
\node[circle,draw] (vR2) at (5.9,0) {};
\node[circle,draw] (vR3) at (7.1,0) {};
\draw[->] (v0)--(v1) node[midway,above]{\(1\)};
\draw[->] (v1)--(dots1) node[midway,above]{\(2\)};
\draw[->] (dots1)--(vR) node[midway,above]{\(R\)};
\draw[->] (vR)--(vR1) node[midway,above]{\(1\)};
\draw[->] (vR1)--(vR2) node[midway,above]{\(1\)};
\draw[->] (vR2)--(vR3) node[midway,above]{\(1\)};
\end{tikzpicture}
\caption{A branch \(\Gamma_R\) for \(K=2\).}
\label{fig:branch}
\end{figure}
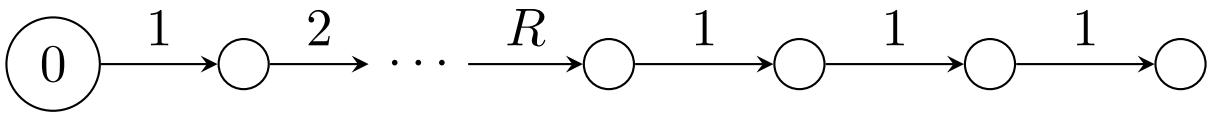

\begin{lemma}\label{lem:treebasic}
\begin{enumerate}[label=(\roman*)]
\item \(X_K\) is a complete metric space and \(T_K\) is continuous.
\item \(0\) is the unique fixed point of \(T_K\), and every orbit of \(T_K\) converges to \(0\).
\item \(T_K(X_K)\) is unbounded.
\end{enumerate}
\end{lemma}

\begin{proof}
(i) All distinct points of \(X_K\) have distance at least \(1\), because all edge lengths are at least \(1\). Thus every Cauchy sequence in \(X_K\) is eventually constant, so \(X_K\) is complete. In particular, every point is isolated and \(T_K\) is continuous.

(ii) The only fixed point is \(0\), since \(T_Kv_{j,R}=v_{j-1,R}\) for \(j\ge1\). Moreover,
\begin{equation}
T_K^nv_{j,R}=v_{\max\{j-n,0\},R}\to0
\end{equation}
as \(n\to\infty\).

(iii) The point \(v_{R+K,R}\) belongs to \(T_K(X_K)\) (it is the image of \(v_{R+K+1,R}\)), and its distance to \(0\) tends to infinity as \(R\to\infty\). Hence \(T_K(X_K)\) is unbounded.
\end{proof}

The proof relies on the fact that the \((K+1)\)-window can see the hidden edge of length \(R\) at the outer end of a branch. We first record the resulting height estimate.

\begin{lemma}\label{lem:height}
Let \(K\ge0\), let \(x,y\in X_K\) be distinct, and suppose that
\begin{equation}
U_{T_K}^{(K+1)}(x,y)\le t.
\end{equation}
Write \(x=v_{i,R}\) and \(y=v_{j,S}\). Then
\begin{equation}
i\le t+K+1,\qquad j\le t+K+1.
\end{equation}
Here the \emph{height} of a vertex \(v_{i,R}\) is the index \(i\), i.e.\ the number of steps needed to reach the root.
\end{lemma}

\begin{proof}
We prove the bound for \(x=v_{i,R}\). The argument for \(y\) is identical. We distinguish three cases.

If \(i=0\), the bound is trivial. If \(1\le i\le R\), then \(U_{T_K}^{(K+1)}(x,y)\) contains the increment
\begin{equation}
d(v_{i,R},T_Kv_{i,R})=e_{i,R}=i,
\end{equation}
hence \(i\le t\).

If \(R<i\le R+K\), then either \(i\le K\), in which case \(i\le K\le t+K+1\), or \(i>K\). In the latter case the \(K\)-th increment is
\begin{equation}
d(T_K^Kv_{i,R},T_K^{K+1}v_{i,R})=e_{i-K,R}=i-K,
\end{equation}
because \(1\le i-K\le R\). Since the definition of \(U^{(K+1)}\) includes the increments of orders \(0,1,\dots,K\), we obtain \(i-K\le t\), hence \(i\le t+K\).

Finally suppose \(i=R+K+1\). Then
\begin{equation}
T_K^{K+1}v_{i,R}=v_{R,R}.
\end{equation}
Since \(x\ne y\), we compare \(T_K^{K+1}x=v_{R,R}\) with \(T_K^{K+1}y\). If \(y\) lies in the same branch, then \(T_K^{K+1}y\) is at a level below \(R\), or equals \(0\), and the path from \(v_{R,R}\) to \(T_K^{K+1}y\) passes through the edge of length \(R\). If \(y\) lies in a different branch, the path from \(v_{R,R}\) to \(T_K^{K+1}y\) passes through the root, and the distance from \(v_{R,R}\) to the root is at least \(R\). In both cases,
\begin{equation}
d(T_K^{K+1}x,T_K^{K+1}y)\ge R.
\end{equation}
Thus
\begin{equation}
U_{T_K}^{(K+1)}(x,y)\ge R,
\end{equation}
and consequently \(i=R+K+1\le t+K+1\). This proves the lemma.
\end{proof}

\begin{proposition}\label{prop:inCK1}
For every \(K\ge0\), \(T_K\in\mathcal C_{K+1}\).
\end{proposition}

\begin{proof}
Set \(U:=U_{T_K}^{(K+1)}\) and \(L:=L_{T_K}^{(K+1)}\). For \(t\ge0\) put
\begin{equation}
M:=t+K+1
\end{equation}
and define
\begin{equation}\label{eq:explicitpsi}
\psi_n(t):=
\begin{cases}
M(M+1),& t>0,\ n\le M,\\
0,& n>M\ \text{or}\ t=0.
\end{cases}
\end{equation}
Each \(\psi_n\) is nonnegative and finite, \(\psi_n(0)=0\), and \(\psi_n\) is nondecreasing in \(t\). In particular, it is bounded on every bounded interval.

We verify \eqref{eq:CK}. First suppose that \(x=y\). Then \(L(T_K^nx,T_K^ny)=0\) for every \(n\), so the required inequality is trivial.

Now suppose that \(x\ne y\) and \(U(x,y)\le t\). Since \(U(x,y)\ge d(x,y)>0\), we have \(t>0\). By Lemma~\ref{lem:height}, both \(x\) and \(y\) have height at most \(M=t+K+1\). Consequently, for every \(n\ge0\), both \(T_K^nx\) and \(T_K^ny\) have height at most \(M\). If \(n>M\), then both are equal to \(0\), and hence \(L(T_K^nx,T_K^ny)=0\). If \(n\le M\), then, using the basic inequality \(L^{(K+1)}(z,w)\le d(Tz,Tw)\),
\begin{equation}\label{eq:Lbound}
L(T_K^nx,T_K^ny)
\le d(T_K^{n+1}x,T_K^{n+1}y).
\end{equation}
Both points \(T_K^{n+1}x\) and \(T_K^{n+1}y\) have height at most \(M\). The distance between two vertices of height at most \(M\) is at most \(M(M+1)\). Within one branch it is at most
\begin{equation}
1+2+\cdots+M=\frac{M(M+1)}{2},
\end{equation}
and between different branches it is the sum of two such quantities. Thus
\begin{equation}
L(T_K^nx,T_K^ny)\le M(M+1)=\psi_n(t).
\end{equation}
This proves \eqref{eq:CK}.

It remains to verify the convergence of the moduli. Let \(B>0\). If \(n>B+K+1\), then for every \(t\in[0,B]\) we have \(n>t+K+1\). Hence \(\psi_n(t)=0\) by \eqref{eq:explicitpsi}. Therefore \(\psi_n\to0\) uniformly on \([0,B]\). Since the zero function is a Boyd--Wong function, we have shown \(T_K\in\mathcal C_{K+1}\).
\end{proof}

\begin{proposition}\label{prop:notCK}
For every \(K\ge0\), \(T_K\notin\mathcal C_K\).
\end{proposition}

\begin{proof}
We distinguish two cases.

\smallskip
\noindent\textbf{Case \(K=0\).} Here \(\mathcal C_0\) is the locally bounded form of Kirk's class, and the branch \(\Gamma_R\) has edge lengths \(1,2,\dots,R,1\). Put
\begin{equation}
x_R:=v_{R,R},\qquad y_R:=v_{R+1,R}.
\end{equation}
Then \(d(x_R,y_R)=1\), while
\begin{equation}
d(T_Kx_R,T_Ky_R)=d(v_{R-1,R},v_{R,R})=e_{R,R}=R.
\end{equation}
If \(T_0\) were in \(\mathcal C_0\), Kirk's condition with \(n=1\) would give
\begin{equation}
R\le\psi_1(1)\qquad\text{for every }R\ge1,
\end{equation}
which is impossible because \(\psi_1(1)\) is finite. Thus \(T_0\notin\mathcal C_0\). The argument uses only the finiteness of \(\psi_1(1)\), so it also rules out membership in Kirk's class without the local boundedness convention.

\smallskip
\noindent\textbf{Case \(K\ge1\).} Put
\begin{equation}
x_R:=v_{R+K,R},\qquad y_R:=v_{R+K+1,R}.
\end{equation}
We claim that
\begin{equation}\label{eq:Uone}
U_{T_K}^{(K)}(x_R,y_R)=1.
\end{equation}
Indeed, the aligned distances \(d(T_K^jx_R,T_K^jy_R)\) with \(0\le j\le K\) are the edges \(e_{R+K+1-j,R}\), whose indices lie between \(R+1\) and \(R+K+1\). All increments appearing in \(U_{T_K}^{(K)}\) are among the edges with indices at least \(R+1\). By \eqref{eq:edges}, all these lengths are \(1\), which proves \eqref{eq:Uone}.

On the other hand, after \(K\) iterations,
\begin{equation}
T_K^Kx_R=v_{R,R},\qquad T_K^Ky_R=v_{R+1,R}.
\end{equation}
The pair \((v_{R+1,R},v_{R,R})\) is a forward adjacent pair, so Lemma~\ref{lem:basicK}(iv) gives
\begin{equation}
L_{T_K}^{(K)}\bigl(v_{R+1,R},v_{R,R}\bigr)
=d(T_Kv_{R+1,R},T_Kv_{R,R})
=d(v_{R,R},v_{R-1,R})
=e_{R,R}=R.
\end{equation}
By symmetry of \(L_{T_K}^{(K)}\) (Lemma~\ref{lem:basicK}(i)), reversing the pair gives
\begin{equation}
L_{T_K}^{(K)}\bigl(T_K^Kx_R,T_K^Ky_R\bigr)
=L_{T_K}^{(K)}\bigl(v_{R,R},v_{R+1,R}\bigr)
=R.
\end{equation}
If \(T_K\in\mathcal C_K\), then applying \eqref{eq:CK} to \((x_R,y_R)\) with \(n=K\) yields
\begin{equation}
R\le\psi_K(1)\qquad\text{for every }R\ge1,
\end{equation}
again impossible for a finite-valued \(\psi_K(1)\). Therefore \(T_K\notin\mathcal C_K\).
\end{proof}

For \(K\ge1\), the obstruction for \(T_K\) occurs at \(n=K\). Hence the triangular bound in Proposition~\ref{prop:triangular} is sharp.

\begin{theorem}\label{thm:hierarchy}
For every \(K\ge0\),
\begin{equation}
\mathcal C_K\subsetneq\mathcal C_{K+1}.
\end{equation}
Consequently,
\begin{equation}
\mathcal C_0\subsetneq\mathcal C_1\subsetneq\mathcal C_2\subsetneq\cdots.
\end{equation}
\end{theorem}

\begin{proof}
The inclusions are Proposition~\ref{prop:nested}. The strictness at \(K=0\) follows from Proposition~\ref{prop:notCK} with \(K=0\) and Proposition~\ref{prop:inCK1} with \(K=0\). The strictness at \(K\ge1\) follows from Propositions~\ref{prop:inCK1} and \ref{prop:notCK}. All separating maps \(T_K\) have the properties listed in Lemma~\ref{lem:treebasic}.
\end{proof}

The strictness argument can be summarized as follows. For each \(K\), the map \(T_K\) lies in \(\mathcal C_{K+1}\) and outside \(\mathcal C_K\). Since \(\mathcal C_K\subseteq\mathcal C_{K+1}\), this directly proves the strict inclusion. For \(K\ge1\), the classes \(\mathcal C_0\) and \(\mathcal C_1\) are contained in \(\mathcal C_K\), so \(T_K\) is also outside both \(\mathcal C_0\) and \(\mathcal C_1\). Thus \(T_K\) is not in the regular Kirk class. For \(K=0\), the map \(T_0\) gives the separation \(\mathcal C_0\subsetneq\mathcal C_1\). The maps \(T_K\) are therefore the required witnesses both for the finite-window hierarchy and for its strict extension of the one-step classes.

Let \(\mathcal K\) denote the original Kirk class, namely the class defined by \eqref{eq:kirk} without the requirement that each \(\psi_n\) be bounded on bounded intervals. Thus \(\mathcal C_0\subseteq\mathcal K\).

\begin{theorem}[Kirk saturation]\label{thm:saturation}
Let \(X\) be a complete metric space and let \(K\ge0\). Define
\begin{equation}
\widehat{\mathcal C}_0:=\mathcal K,\qquad
\widehat{\mathcal C}_K:=\mathcal K\cup\mathcal C_K\quad(K\ge1).
\end{equation}
Then
\begin{equation}
\widehat{\mathcal C}_0\subsetneq\widehat{\mathcal C}_1\subsetneq\widehat{\mathcal C}_2\subsetneq\cdots.
\end{equation}
Moreover, if \(T\in\widehat{\mathcal C}_K\) has a bounded orbit, then \(T\) has a unique fixed point \(z\), and \(T^nx\to z\) for every \(x\in X\).
\end{theorem}

\begin{proof}
The inclusion \(\widehat{\mathcal C}_K\subseteq\widehat{\mathcal C}_{K+1}\) is immediate from \(\mathcal C_K\subseteq\mathcal C_{K+1}\) for \(K\ge1\), and is trivial for \(K=0\).

For strictness, first let \(K=0\). By Proposition~\ref{prop:inCK1} with \(K=0\), we have \(T_0\in\mathcal C_1\). The pair \(x_R=v_{R,R}\), \(y_R=v_{R+1,R}\) satisfies \(d(x_R,y_R)=1\) and \(d(T_0x_R,T_0y_R)=R\). If \(T_0\) belonged to \(\mathcal K\), Kirk's condition at \(n=1\) would give \(R\le\psi_1(1)\) for every \(R\ge1\), which is impossible. Hence \(T_0\notin\mathcal K\), so \(T_0\in\widehat{\mathcal C}_1\setminus\widehat{\mathcal C}_0\).

Now let \(K\ge1\). By Propositions~\ref{prop:inCK1} and~\ref{prop:notCK}, \(T_K\in\mathcal C_{K+1}\) and \(T_K\notin\mathcal C_K\). We show \(T_K\notin\mathcal K\). Put \(x_R=v_{R+K,R}\) and \(y_R=v_{R+K+1,R}\). Then \(d(x_R,y_R)=1\), while
\begin{equation}
T_K^{K+1}x_R=v_{R-1,R},\qquad T_K^{K+1}y_R=v_{R,R},
\end{equation}
and therefore \(d(T_K^{K+1}x_R,T_K^{K+1}y_R)=e_{R,R}=R\). If \(T_K\in\mathcal K\), Kirk's condition at \(n=K+1\) would give \(R\le\psi_{K+1}(1)\) for every \(R\ge1\), again impossible. Thus \(T_K\notin\widehat{\mathcal C}_K\), while \(T_K\in\mathcal C_{K+1}\subseteq\widehat{\mathcal C}_{K+1}\).

For the fixed point statement, let \(T\in\widehat{\mathcal C}_K\). If \(T\in\mathcal K\), the conclusion is Kirk's theorem. If \(K\ge1\) and \(T\in\mathcal C_K\), it is Theorem~\ref{thm:fixed}. These alternatives exhaust \(\widehat{\mathcal C}_K\).
\end{proof}

The meaning of the theorem is that the hierarchy can be extended to contain the full original Kirk class without changing the finite-window classes themselves. At \(K=0\) the class is exactly \(\mathcal K\). For \(K\ge1\) the class consists of the original Kirk class together with the regular \(K\)-window class. Thus regularity is required only on the window branch, and no regularity is imposed on the Kirk branch. The price is that the classes for \(K\ge1\) are unions and not pure finite-window classes. The pure regular hierarchy of Theorem~\ref{thm:hierarchy} remains the structural core, and the present theorem is its formal Kirk saturation. This is a statement about the saturated classes \(\widehat{\mathcal C}_K\). It does not assert that the original arbitrary-moduli class of \cite{Shi2026} contains all Kirk maps.

We now describe the first three separating maps explicitly.

\begin{table}[htbp]
\centering
\footnotesize
\setlength{\tabcolsep}{3pt}
\begin{tabular}{c|c|c|c}
\hline
\(K\) & edge lengths of \(\Gamma_R\) & \((x_R,y_R)\) & separation \\
\hline
\(0\) & \(1,2,\dots,R,1\) & \((v_{R,R},v_{R+1,R})\) & \(d(x_R,y_R)=1,\ d(T_0x_R,T_0y_R)=R\) \\
\(1\) & \(1,2,\dots,R,1,1\) & \((v_{R+1,R},v_{R+2,R})\) & \(U_{T_1}^{(1)}(x_R,y_R)=1,\ L_{T_1}^{(1)}(T_1x_R,T_1y_R)=R\) \\
\(2\) & \(1,2,\dots,R,1,1,1\) & \((v_{R+2,R},v_{R+3,R})\) & \(U_{T_2}^{(2)}(x_R,y_R)=1,\ L_{T_2}^{(2)}(T_2^2x_R,T_2^2y_R)=R\)
\\
\hline
\end{tabular}
\caption{The first three levels of the hierarchy.}
\label{tab:firstlevels}
\end{table}

In the case \(K=0\), the branch \(\Gamma_R\) has one outer unit edge. The pair \((v_{R,R},v_{R+1,R})\) has distance \(1\), while its image under \(T_0\) has distance \(R\). Thus Kirk's condition fails at \(n=1\) uniformly in \(R\). In the case \(K=1\), the branch has two outer unit edges, so the one-step quantities for the outermost pair are both \(1\), while the next iterate reaches the edge of length \(R\). In the case \(K=2\), the branch has three outer unit edges. The two-step quantities see only unit distances, and the third step reaches the edge of length \(R\). The general proof above is the same calculation with \(K+1\) unit edges.

A single branch with a fixed \(R\) does not separate the classes. For fixed \(K\) and \(R\), the relevant value \(\psi_{\max\{K,1\}}(1)\) can be chosen as large as needed, so a finite initial modulus may take a large finite value. The same is true for any finite subfamily of branches. The space \(X_K\) contains a branch for every \(R\ge1\), and the same value \(\psi_{\max\{K,1\}}(1)\) must dominate all of them. This is why the unbounded family of branch lengths is essential and why the failure is not visible from one fixed branch.

For \(K=1\) and \(R=5\), the branch has edge lengths \(1,2,3,4,5,1,1\). With \(x=v_6\) and \(y=v_7\), one has \(U_{T_1}^{(1)}(x,y)=1\) and \(L_{T_1}^{(1)}(T_1x,T_1y)=5\). A single branch with \(R=5\) could be covered by \(\psi_1(1)=5\), while \(T_1\) also contains branches with \(R=6,7,\dots\), for which the same value would have to be at least \(R\).

The finite-window classes can be collected into a natural increasing union
\begin{equation}
\mathcal C_\omega:=\bigcup_{K\ge1}\mathcal C_K.
\end{equation}

\begin{corollary}\label{cor:omega}
If \(T\in\mathcal C_\omega\) has a bounded orbit, then \(T\) has a unique fixed point \(z\), and \(T^nx\to z\) for every \(x\in X\). Moreover, \(\mathcal C_\omega\) is strictly larger than every \(\mathcal C_K\), \(K\ge0\).
\end{corollary}

\begin{proof}
If \(T\in\mathcal C_\omega\), then \(T\in\mathcal C_K\) for some \(K\ge1\). The fixed point statement follows from Theorem~\ref{thm:fixed}. For strictness, if \(K\ge1\), then \(T_K\in\mathcal C_{K+1}\subseteq\mathcal C_\omega\) but \(T_K\notin\mathcal C_K\). If \(K=0\), then \(T_0\in\mathcal C_1\subseteq\mathcal C_\omega\) but \(T_0\notin\mathcal C_0\).
\end{proof}

Since \(\mathcal C_0\) is the regular Kirk class and \(\mathcal C_1\) is the regular class of \cite{Shi2026}, \(\mathcal C_\omega\) strictly contains both one-step classes.

\section{Application to finite-preview screening of SME digital transformation in infrastructure supply chains}\label{sec:applic}

Public infrastructure projects rely on supply chains containing many small and medium-sized enterprises (SMEs). Their digital transformation affects schedule, cost, and information flow in the project. Project owners may require these SMEs to carry out digital transformation roadmaps. A roadmap consists of stages such as readiness assessment, data organization, process integration, platform connection, and cybersecurity upgrading. The owner's program office typically reviews only a finite number of upcoming stages. We model a family of possible roadmaps by a rooted tree of remaining stage-cost profiles. Completing one stage moves a profile to its parent, and the root represents completed transformation. The progress map \(T_K\) advances every roadmap by one stage. The root is the unique fixed point, and every roadmap state eventually reaches it. A \(K\)-preview certificate is a sequence of moduli satisfying the defining condition of \(\mathcal C_K\), built from distances between \(K\)-windows. A \(K\)-window is attached to a pair of consecutive states and contains \(K+1\) consecutive stages. The question is whether one \(K\)-preview certificate can be uniform over a family of SME roadmaps whose later stages are hidden.

For \(K\ge1\), the branches \(\Gamma_R\) of Section~\ref{sec:hierarchy} model a family of SME roadmaps. A roadmap passes through \(K+1\) low-cost digital preparation stages, then a core integration investment of size \(R\), followed by stages of costs \(R-1,\dots,1\). The \(K\)-window sees only the preparation stages, while the \((K+1)\)-window sees the core investment. By Proposition~\ref{prop:notCK}, the common progress map \(T_K\) has no \(K\)-preview certificate. By Proposition~\ref{prop:inCK1}, it has a \((K+1)\)-preview certificate. By Theorem~\ref{thm:saturation}, \(T_K\notin\mathcal K\). Hence this obstruction is not removed by using Kirk's one-step condition. For each \(K\), the \(K\)-preview data are compatible with SMEs whose core integration cost \(R\) is arbitrarily large. No single \(K\)-preview modulus controls all of them.

For \(K=1\), the SMEs with \(R=5\) and \(R=6\) have the same \(K=1\) window data but different later stages.

\begin{table}[htbp]
\centering
\begin{tabular}{c|c|c|c}
\hline
\(R\) & remaining stage costs & \(K=1\) window & \(K=2\) window \\
\hline
\(5\) & \(1,1,5,4,3,2,1\) & \(1,1\) & \(1,1,5\) \\
\(6\) & \(1,1,6,5,4,3,2,1\) & \(1,1\) & \(1,1,6\) \\
\hline
\end{tabular}
\caption{Two SME roadmaps with identical \(K=1\) window data.}
\label{tab:preview}
\end{table}

The figures in the table are relative cost units and do not represent a particular firm. For \(R=5\), the profile \(1,1,5,4,3,2,1\) can be read as two preparation stages of cost \(1\), a core legacy-system integration stage of cost \(5\), and subsequent costs \(4,3,2,1\) for cybersecurity, data migration, process re-engineering, and staff training. For \(R=6\), the core integration has a larger scope.

The \(K=1\) windows are identical, so a program office using only these data cannot determine whether the core integration cost is \(5\) or \(6\). The \(K=2\) window distinguishes the two roadmaps. This illustrates why the required review horizon is not a fixed finite constant in the worst case.

The model has three management implications. A short preview can make an SME roadmap appear inexpensive because the main integration cost lies outside the window. A uniform program rule with a fixed small \(K\) cannot certify all SME roadmaps, since the required horizon can be arbitrarily large. The program office should therefore either require disclosure of the core integration cost or choose a review horizon long enough to reach it. These are worst-case structural conclusions. The model is not an empirical estimate of the distribution of SME integration costs.

For a map \(T\) belonging to some finite-window class, define the required window length
\begin{equation}
\kappa(T):=\min\{j\ge1:T\in\mathcal C_j\},
\end{equation}
with \(\kappa(T)=\infty\) if no such \(j\) exists. Thus \(\mathcal C_\omega\) is precisely the class of maps with finite \(\kappa\). For the maps \(T_K\), the required window length is
\begin{equation}
\kappa(T_K)=K+1.
\end{equation}
Indeed, \(T_K\in\mathcal C_{K+1}\) by Proposition~\ref{prop:inCK1}, while \(T_K\notin\mathcal C_K\) and \(\mathcal C_j\subseteq\mathcal C_K\) for \(j\le K\). Thus \(T_K\notin\mathcal C_j\) for every \(j\) with \(1\le j\le K\), while \(T_K\in\mathcal C_{K+1}\). The required review horizon can therefore be any prescribed finite integer. For instance, \(T_1\) requires a two-stage preview and \(T_2\) requires a three-stage preview. In an infrastructure program, the window length is the number of upcoming transformation stages retained. The hierarchy shows that a larger review horizon may be genuinely necessary. As \(K\) varies, \(\kappa(T_K)=K+1\) is unbounded, so no fixed finite review horizon works uniformly for the whole construction.

\section{Conclusion}\label{sec:discussion}

The finite-window construction yields an infinite strictly increasing chain.
\begin{equation}
\mathcal C_0\subsetneq\mathcal C_1\subsetneq\mathcal C_2\subsetneq\cdots.
\end{equation}
For every \(K\), the map \(T_K\) satisfies the condition at level \(K+1\) and fails it at level \(K\). Since \(\mathcal C_j\subseteq\mathcal C_K\) for \(j\le K\), it fails every lower level, and hence is a genuine separator at level \(K\). Each \(T_K\) has a unique fixed point, every orbit converges to it, and the construction covers the base level \(\mathcal C_0\subsetneq\mathcal C_1\). Moreover, \(T_0\) belongs to the original one-step class of \cite{Shi2026} and fails Kirk's condition. Thus a strict separator is already present in the original one-step class. The strict chain itself is established for the regular classes. The Kirk saturation theorem extends this chain to a strict chain containing the full original Kirk class: the \(K=0\) level is \(\mathcal K\), and each \(K\ge1\) level is \(\mathcal K\cup\mathcal C_K\). This is a formal extension of the hierarchy and does not assert that the original arbitrary-moduli class of \cite{Shi2026} contains all Kirk maps. The triangular property of Proposition~\ref{prop:triangular} shows that at time \(n\) only windows \(K\le n\) can obstruct membership. The union \(\mathcal C_\omega\) inherits the fixed point theorem and is strictly larger than every finite-window class. In particular, \(\mathcal C_\omega\) strictly contains both the regular Kirk class and the regular class of \cite{Shi2026}. A normed-space realization and a quantitative version of the finite-window estimates are natural directions for further work.

\section*{Declarations}

\noindent\textbf{Funding.} This work was supported by the 2025 Joint Social Science Research Project of the Research Center of Hubei Micro and Small Enterprises Development, School of Economics and Management, Hubei Engineering University, and the Xiaogan Federation of Social Sciences (No.~LH202507).

\noindent\textbf{Competing interests.} The author declares no competing interests.

\noindent\textbf{Data availability.} Data sharing is not applicable to this article as no datasets were generated or analyzed.

\noindent\textbf{Declaration of generative AI.} DeepSeek-V3 was used solely for language polishing.

\end{document}